\documentclass[11pt,a4paper,reqno,oneside]{amsart}
\title[Computing the corank for finitely presented groups]{Computing the corank for finitely presented groups in polynomial space}
\author{Kamillo Ferry}
\address{Imperial College London, Department of Mathematics, London SW7 2AZ, United Kingdom}
\email[Corresponding author]{k.ferry@imperial.ac.uk}


\usepackage{environ}
\usepackage{tabularx}
\usepackage{enumitem}
\makeatletter
\usepackage[fixamsmath,disallowspaces]{mathtools}
\usepackage{amsmath}
\usepackage{amssymb}
\usepackage{amsthm}
\usepackage{stmaryrd}

\usepackage[mathscr]{euscript}

\usepackage[breakable,xparse]{tcolorbox}

\usepackage{booktabs}

\usepackage{graphicx}
\usepackage{standalone}
\usepackage{subcaption}
\usepackage{algorithmicx}
\usepackage[plain]{algorithm}
\usepackage[noend]{algpseudocode}

\usepackage{tikz}
\usetikzlibrary{decorations.pathreplacing}
\usetikzlibrary{positioning,fit}
\usetikzlibrary{graphs,graphs.standard}
\usetikzlibrary{cd}
\usetikzlibrary{shapes}
\usetikzlibrary{arrows,arrows.meta}
\usetikzlibrary{chains}
\usetikzlibrary{calc}
\usetikzlibrary{fit}
\usetikzlibrary{calc}
\usetikzlibrary{patterns,patterns.meta}

\usepackage{pgfplots}
\pgfplotsset{compat=1.18}

\usepackage{xparse}

\usepackage{hyperref}
\usepackage[backend=biber,style=numeric,maxbibnames=99,backref,backrefstyle=none]{biblatex}

\usepackage[nameinlink]{cleveref}

\theoremstyle{plain}
\newtheorem{theorem}{Theorem}
\numberwithin{theorem}{section}
\newtheorem{proposition}[theorem]{Proposition}
\newtheorem{lemma}[theorem]{Lemma}
\newtheorem{corollary}[theorem]{Corollary}

\theoremstyle{definition}
\newtheorem{definition}[theorem]{Definition}
\newtheorem{example}[theorem]{Example}

\theoremstyle{remark}
\newtheorem{remark}[theorem]{Remark}

\AddToHook{env/proposition/begin}{\crefalias{theorem}{proposition}}
\AddToHook{env/lemma/begin}{\crefalias{theorem}{lemma}}
\AddToHook{env/corollary/begin}{\crefalias{theorem}{corollary}}
\AddToHook{env/conjecture/begin}{\crefalias{theorem}{conjecture}}
\AddToHook{env/definition/begin}{\crefalias{theorem}{definition}}
\AddToHook{env/example/begin}{\crefalias{theorem}{example}}
\AddToHook{env/remark/begin}{\crefalias{theorem}{remark}}
\AddToHook{env/observation/begin}{\crefalias{theorem}{observation}}

\usepackage{xcolor} 
\definecolor{cornflowerblue}{HTML}{6495ED}
\definecolor{apricot}{HTML}{FBCEB1}
\definecolor{pastelred}{HTML}{ff6961}
\definecolor{pastelgreen}{HTML}{77dd77}

\newcommand{\numberClassFont}[1]{\protect\ensuremath{\mathbb{#1}}}     

\newcommand{\complClFont}[1]{\protect\ensuremath{\mathsf{#1}}}         

\newcommand{\problemFont}[1]{\protect\ensuremath{\mathsf{#1}}}         

\newcommand{\ZZ}{\numberClassFont{Z}}
\newcommand{\NN}{\numberClassFont{N}}

\newcommand{\QQ}{\numberClassFont{Q}}

\usepackage{faktor}

\newcommand{\DP}{\complClFont{P}}
\newcommand{\NP}{\complClFont{NP}}
\newcommand{\PSPACE}{\complClFont{PSPACE}}

\newcommand{\FPSPACE}{\complClFont{FPSPACE}}

\newcommand{\FPT}{\complClFont{FPT}}

\newcommand{\XP}{\complClFont{XP}}
\newcommand{\W}[1]{\protect\ensuremath{\complClFont{W}\ifx#1\empty\else\mathsf{[#1]}\fi}}
\newcommand{\A}[1]{\protect\ensuremath{\complClFont{A}\ifx#1\empty\else\mathsf{[#1]}\fi}}

\newcommand{\lab}{{\complClFont{label}}}

\newcommand{\para}{\complClFont{para}\text-}

\newcommand{\decproblem}[1]{\problemFont{#1}}

\newcommand{\IS}{\problemFont{Independent\text-Set}}

\newcommand{\pIS}{\decproblem{p\text-Independent\text-Set}}

\newcommand{\WSAT}[1]{\ensuremath{\problemFont{WSAT}\ifx#1\empty\else(#1)\fi}}

\colorlet{maincolorDark}{gray}

\algnewcommand\algorithmicOutput{\textbf{Output:}}
\algnewcommand\Output{\item[\algorithmicOutput]}
\algnewcommand\algorithmicInput{\textbf{Input:}}
\algnewcommand\Input{\item[\algorithmicInput]}

\@ifclassloaded{beamer}{}{%

\newcommand{\problemtitle}[1]{\gdef\@problemtitle{#1}}
\newcommand{\probleminput}[1]{\gdef\@probleminput{#1}}
\newcommand{\problemquestion}[1]{\gdef\@problemquestion{#1}}
\NewEnviron{problem}{
  \problemtitle{}\probleminput{}\problemquestion{}
  \BODY
  \par\addvspace{.5\baselineskip}
  \noindent
  \begin{tcolorbox}[arc=0.5mm]
    \begin{tabularx}{\textwidth}{@{\hspace{\parindent}} l X p{10cm}}
      \multicolumn{2}{@{\hspace{\parindent}}l}{\@problemtitle} \\
      \textbf{Input:} & \@probleminput \\
      \textbf{Question:} & \@problemquestion
    \end{tabularx}
  \end{tcolorbox}
  \par\addvspace{.5\baselineskip}
}

\newcommand{\problemparameter}[1]{\gdef\@problemparameter{#1}}
\NewEnviron{paramproblem}{
  \problemtitle{}\probleminput{}\problemparameter{}\problemquestion{}
  \BODY
  \par\addvspace{.5\baselineskip}
  \noindent
  \begin{tcolorbox}[arc=0.5mm]
  \begin{tabularx}{\textwidth}{@{\hspace{\parindent}} l X p{10cm}}
    \multicolumn{2}{@{\hspace{\parindent}}l}{\@problemtitle} \\
    \textbf{Input:} & \@probleminput \\
    \textbf{Parameter:} & \@problemparameter \\
    \textbf{Question:} & \@problemquestion
  \end{tabularx}
  \end{tcolorbox}
  \par\addvspace{.5\baselineskip}
}

\definecolor{automata-bg}{HTML}{D1CDB7}
\definecolor{automata-fg}{HTML}{454138}
\newtcolorbox{algobox}{colback=automata-bg,colframe=automata-fg, arc=0.5mm}
}

\algnewcommand\algorithmicswitch{\textbf{switch}}
\algnewcommand\algorithmiccase{\textbf{case}}

\algnewcommand\algorithmicassert{\texttt{assert}}
\algnewcommand\Assert[1]{\State \algorithmicassert(#1)}%
\algdef{SE}[SWITCH]{Switch}{EndSwitch}[1]{\algorithmicswitch\ #1\ \algorithmicdo}{\algorithmicend\ \algorithmicswitch}%
\algdef{SE}[CASE]{Case}{EndCase}[1]{\algorithmiccase\ #1:}{\algorithmicend\ \algorithmiccase}%
\algtext*{EndSwitch}%
\algtext*{EndCase}%
\makeatother

\usepackage{standalone}

\usepackage{setspace}
\usepackage[headings]{fullpage}

\usepackage{dsfont}
\usepackage{accents}

\usepackage{eqnarray}

\usepackage{faktor}
\usepackage{ytableau}

\hypersetup{
    bookmarksopen,
    bookmarksnumbered,
    pdftitle={Computing the corank for finitely presented groups in polynomial space},
    pdfauthor={Kamillo Ferry},
    pdfkeywords={corank, finitely presented groups, right-angled Artin groups, computational complexity},
    pdfstartview={FitH},
    pdfencoding=auto
}

\let\originalmiddle=\middle
\def\middle#1{\mathrel{}\originalmiddle#1\mathrel{}}

\newcommand{\corank}{\operatorname{corank}}
\newcommand{\Corank}{\problemFont{Corank}}
\newcommand{\pCorank}{\decproblem{p\text-Corank}}

\begin{document}

\begin{abstract}
    We show that the corank of a finitely presented group can be
    computed in polynomial space, answering a question of Elder,
    Shen and Wei\ss. The algorithm uses equations with rational
    constraints over free groups and a criterion for the existence
    of free quotients based on reduction modulo two.

    For every fixed \(k\geq 2\), deciding whether a finitely presented
    group admits an epimorphism onto the free group of rank \(k\) is
    \NP-hard, whereas the case \(k=1\) is decidable in polynomial time.
    Assuming \(\DP\neq\NP\), we also establish a dichotomy in the number of occurrences of
    each generator. The corank is computable in polynomial time if
    every generator occurs at most twice, while three occurrences
    suffice to encode arbitrary finite presentations.
\end{abstract}

\maketitle

\section{Introduction}
The corank of a finitely presented group \(G\) is the largest rank of a free group that
\(G\) surjects onto, that is \[
    \corank(G) = \max\{\, k\geq 0 \mid G\twoheadrightarrow F_k \,\}.
\] 

The rank of \(G\), the smallest cardinality of a generating set, is not computable, 
since already triviality is undecidable by \citeauthor{Adian:1955} and \citeauthor{Rabin:1958}~\cite{Adian:1955,Rabin:1958}.
In contrast, \citeauthor{Razborov:1985} proved that the corank is computable, 
with an algorithm for which no upper bound is known~\cite{Razborov:1985}.
Already Makanin's scheme for solving equations in free groups is not primitive recursive~\cite{Diekert.Gutierrez.Hagenah:2005}, 
and \citeauthor{Elder.Shen.Weiss:2026} note that the complexity of computing the Makanin--Razborov diagrams on which Razborov's algorithm runs is not known, 
and expect it to be at least doubly exponential space~\cite[Sect.~5.1]{Elder.Shen.Weiss:2026}.

In this paper, we show that the corank of a finitely presented group can be computed 
in polynomial space.
Our algorithm uses existentially quantified equations with rational constraints over free groups, 
together with a criterion for the existence of free quotients based on reduction modulo two.

We also establish lower bounds for computing the corank.
For every fixed \(k\geq 2\), deciding whether the corank is at
least \(k\) is \NP-hard. The proof encodes instances of
\problemFont{Positive\text-1\text-in\text-3\text-SAT} in finite presentations whose
non-cyclic free images determine satisfying assignments.
In contrast, the case \(k=1\) is decidable in polynomial time
by considering the abelianisation.
So for every fixed \(k\geq 2\), the problem lies between \NP-hard and \PSPACE. 
We do not know whether \Corank{} is in \NP.

Assuming \(\DP\neq\NP\), the number of occurrences of each generator also determines
a complexity boundary. If every generator occurs at most twice,
the corank is computable in polynomial time, whereas three
occurrences suffice to encode arbitrary finite presentations.
For right-angled Artin groups, the corank is precisely the
independence number of the defining graph, yielding classical
and parametrised lower bounds already on this class.

\subsection{Related work}
\citeauthor{Razborov:1985}~\cite[\S9, Thm.~3]{Razborov:1985} gives an algorithm to compute the maximum rank of the subgroup generated by a solution of a system of equations over a free group. 
In particular, this yields decidability of the epimorphism problem from finitely presented groups to finitely generated free groups. 
This consequence is also discussed by \citeauthor{Elder.Shen.Weiss:2026}~\cite[Thm.~5.1, Lem.~5.2]{Elder.Shen.Weiss:2026}, 
who ask for bounds on the complexity of computing the rank of a system of equations without constants over a free group \(F_d\), 
for instance whether this is possible in \PSPACE~\cite[Open question~5.1]{Elder.Shen.Weiss:2026}.
For \(d\geq 2\), the rank of a system of equations without constants over \(F_d\) equals the corank of the group \(G\) presented by the system. 
Indeed, a solution generates a free quotient of \(G\). 
Conversely, every finitely generated free group embeds in \(F_d\): 
for two distinct basis elements \(a,b\) of \(F_d\), the elements \(a^iba^{-i}\), \(1\leq i\leq r\), freely generate a subgroup of rank \(r\). 
So every free quotient gives rise to a solution of the same rank. 
For \(d=1\), the rank is \(\min\{1,\corank(G)\}\).
Consequently, \Cref{cor:corank-fpspace}, together with \Cref{prop:corank-one}, 
answers Open question~5.1 of \cite{Elder.Shen.Weiss:2026} affirmatively.
Since the rank equals the corank for \(d\geq 2\), \Cref{thm:corank-fixed-k-np-hard} makes computing the rank over \(F_d\) 
\NP-hard for every fixed \(d\geq 2\). 
So we give both lower and upper bounds for Open question~5.1 of~\cite{Elder.Shen.Weiss:2026}.

\section{Preliminaries}
\subsection{Finitely presented groups}
A \emph{finite presentation} \(\langle X\mid R\rangle\) consists of a finite set \(X\) of generators 
and a finite list \(R\) of relators, which are words over \(X\cup X^{-1}\).
It presents the group \(G=F(X)/\langle\!\langle R\rangle\!\rangle\), 
where \(F(X)\) is the free group on \(X\) and \(\langle\!\langle R\rangle\!\rangle\) the normal closure of \(R\).
We denote by \(F_k\) the free group of rank \(k\) and by \(e\) the identity.

Free quotients of a group \(G\) arise as images of homomorphisms \(G\to F_k\),
which are subgroups of a free group. Such subgroups are controlled by the following classical result.
\begin{theorem}[Nielsen--Schreier~{\cite[Prop.~I.3.8]{Lyndon.Schupp:1977}}]\label{thm:nielsen-schreier}
    Every subgroup of a free group is free.
\end{theorem}
In particular, the image of every homomorphism \(G\to F_k\) is itself a free group.
The rank of a free group is well-defined, and \(F_k\) is not generated by fewer than \(k\) elements.
In particular, for \(G=\langle X\mid R\rangle\), we have \(\corank(G)\leq|X|\).

We also make use of the following construction of a group from a graph.
\begin{definition}
    Let \(\Gamma = (V,E)\) be a simplicial graph. The \emph{right-angled Artin group} \(A_\Gamma\) associated 
    to \(\Gamma\) is given by the presentation \[
        A_\Gamma = \langle\,
            V \mid [v,u] \text{ for } \{v,u\}\in E
        \,\rangle.
    \]
\end{definition}
A set \(S\subseteq V\) is \emph{independent} if no two of its elements are adjacent, 
and the \emph{independence number} \(\alpha(\Gamma)\) is the largest size of an independent set in \(\Gamma\).

\subsection{Complexity}
Fix a finite alphabet \(\Sigma\). A \emph{decision problem} is a set \(L\subseteq\Sigma^*\).
We write \DP, \NP{} and \PSPACE{} for the problems decidable in deterministic polynomial time,
nondeterministic polynomial time and polynomial space, respectively, 
so that \(\DP\subseteq\NP\subseteq\PSPACE\).
Similarly, \FPSPACE{} denotes the class of functions \(\Sigma^*\to\Sigma^*\) computable 
by a deterministic Turing machine using polynomial space on its work tapes and 
writing an output of polynomial length.

A problem is \emph{\NP-hard} if every problem in \NP{} reduces to it by a polynomial-time many-one reduction,
and \emph{\NP-complete} if it additionally belongs to \NP.

A \emph{parametrised problem} is a set \(L\subseteq\Sigma^*\times\NN\). 
The second coordinate of an instance \((x,k)\) is its \emph{parameter}.
For fixed \(k\), the \emph{\(k\)-th slice} of \(L\) is the decision problem \(L_k = \{\,x \mid (x,k)\in L\,\}\).
The problem \(L\) is \emph{fixed-parameter tractable}, \(L\in\FPT\), 
if \((x,k)\in L\) can be decided in time \(f(k)\cdot|x|^{O(1)}\), 
it lies in \XP{} if \((x,k)\in L\) can be decided in time \(|x|^{f(k)}+f(k)\), 
and it lies in \para\NP{} if \((x,k)\in L\) can be decided by a nondeterministic algorithm 
in time \(f(k)\cdot|x|^{O(1)}\), in each case for a computable function \(f\).
Membership in \FPT{} or \XP{} implies polynomial-time decidability of every
slice. For \FPT, the degree of the polynomial is additionally
required to be independent of \(k\).

A \emph{parametrised reduction} from \(L\) to \(L'\) is a map \((x,k)\mapsto(x',k')\), 
computable in time \(f(k)\cdot|x|^{O(1)}\), such that \((x,k)\in L\) if and only if \((x',k')\in L'\), 
and \(k'\leq g(k)\), for computable functions \(f,g\).
Similarly to classical hardness and completeness, for a class \(\mathcal{C}\) of 
parametrised problems, \(L\) is \emph{\(\mathcal{C}\)-hard} if every problem in 
\(\mathcal{C}\) has a parametrised reduction to \(L\), 
and \emph{\(\mathcal{C}\)-complete} if moreover \(L\in\mathcal{C}\).
We write \W{1} for the class of parametrised problems with a parametrised reduction to \pIS{}, 
the parametrisation by \(k\) of the problem \IS{} below.

\subsection{Decision problems}
We study the computation of the corank through the corresponding
decision problem, which asks whether a given group admits a free
quotient of rank at least \(k\). This leads to the following problem.
\begin{problem}
    \problemtitle{\Corank}
    \probleminput{A finite presentation \(\langle X\mid R\rangle\) of a group \(G\), \(k\in\NN\)}
    \problemquestion{Is \(\operatorname{corank}(G)\geq k\)?}
\end{problem}
We denote by \(\pCorank\) the parametrisation of
\Corank{} by \(k\), and by \(\pCorank_k\)
its restriction to a fixed value of \(k\).

We measure the size of a finite presentation \(\langle X\mid R\rangle\) by \(|X|+\sum_{r\in R}|r|\).
We assume that relators are non-empty, since the size measure ignores empty ones.

The lower bounds in \Cref{sec:lower-bounds} are obtained by reductions from
two classical \NP-complete problems. For the parametrised lower
bound we use \IS{}, and for hardness at fixed
\(k\geq 2\) we use \problemFont{Positive\text-1\text-in\text-3\text-SAT}.
\begin{problem}
    \problemtitle{\IS}
    \probleminput{A finite simplicial graph \(\Gamma\), \(k\in\NN\)}
    \problemquestion{Is \(\alpha(\Gamma)\geq k\)?}
\end{problem}
\begin{theorem}[{\cite[GT20]{Garey.Johnson:1979}}]
    \(\IS{}\) is \(\NP\)-complete.
\end{theorem}
\begin{problem}
    \problemtitle{\problemFont{Positive\text-1\text-in\text-3\text-SAT}}
    \probleminput{A Boolean formula \(\Phi\) in conjunctive normal form with exactly three distinct positive literals per clause}
    \problemquestion{Is there a truth assignment under which exactly one literal in each clause is true?}
\end{problem}
We identify a clause \(X_i\lor X_j\lor X_\ell\) with the triple \((i,j,\ell)\).
Thus a satisfying assignment is a vector \(\sigma\in\{0,1\}^n\) such that
\[
    \sigma_i+\sigma_j+\sigma_\ell=1
\]
over the integers for every clause \((i,j,\ell)\) of \(\Phi\).
\begin{theorem}[{\cite[LO4]{Garey.Johnson:1979}}]\label{thm:p1in3sat-np-complete}
    \problemFont{Positive\text-1\text-in\text-3\text-SAT} is \(\NP\)-complete.
\end{theorem}

\section{Lower bounds}\label{sec:lower-bounds}
We start with lower bounds on the computational complexity of computing the corank.
The following is a group-theoretic fact that is used in several places.
\begin{lemma}\label{lem:free-centralisers}
    Let \(F\) be a free group.
    \begin{enumerate}[label=(\roman*), ref=\roman*]
        \item The centraliser \(C_F(g)\) of every \(g\in F\setminus\{e\}\) is infinite cyclic.
            \label{lem:free-centralisers:cyclic}
        \item Every non-trivial abelian subgroup of \(F\) is contained in a unique maximal cyclic subgroup.
            \label{lem:free-centralisers:abelian}
        \item Every maximal cyclic subgroup \(C\) of \(F\) is malnormal, 
            that is \[C\cap gCg^{-1}=\{e\} \text{ for } g\in F\setminus C.\]
            \label{lem:free-centralisers:malnormal}
    \end{enumerate}
    \begin{proof}
        \begin{enumerate}[label=(\roman*), ref=\roman*]
        \item \(C_F(g)\) is free by \Cref{thm:nielsen-schreier} and has non-trivial centre, so it is infinite cyclic.

        \item Let \(D\) be a non-trivial abelian subgroup and \(x\in D\setminus\{e\}\).
        Then \(D\subseteq C_F(x)\), and every cyclic subgroup containing \(D\) centralises \(x\), 
        so \(C_F(x)\) is the unique maximal cyclic subgroup containing \(D\).

        \item Let \(x\in C\cap gCg^{-1}\) be non-trivial.
        Both cyclic groups are contained in \(C_F(x)\), so maximality gives \(C=C_F(x)=gCg^{-1}\).
        Thus \(g\) normalises \(C=\langle c\rangle\), so \(gcg^{-1}=c^{\pm1}\) and \(g^2\neq e\) commutes with \(c\).
        Hence \(C\subseteq C_F(g^2)\), and maximality gives \(C=C_F(g^2)\ni g\). \qedhere
        \end{enumerate}
    \end{proof}
\end{lemma}

\begin{proposition}\label{prop:corank-raag}
    Let \(\Gamma=(V,E)\) be a finite simplicial graph. Then \(\operatorname{corank}(A_\Gamma)=\alpha(\Gamma)\).
    \begin{proof}
        As observed by \citeauthor{Baik.Petri.Raimbault:2020}~\cite[Section 1.2.1]{Baik.Petri.Raimbault:2020}, 
        sending the generators outside an independent set \(S\) to the identity gives an epimorphism \(A_\Gamma\to F(S)\), 
        since every relator contains a generator outside \(S\).
        Hence \(\corank(A_\Gamma)\geq\alpha(\Gamma)\).

        Conversely, let \(\psi\colon A_\Gamma\to F_k\) be surjective.
        Passing to abelianisations modulo two gives a surjective linear map
        \[
            \mathbb{F}_2^V\to\mathbb{F}_2^k.
        \]
        Choose \(k\) vertices whose images form a basis.
        Adjacent vertices have commuting images in \(F_k\), which therefore generate a cyclic subgroup 
        by \Cref{lem:free-centralisers}(\ref{lem:free-centralisers:abelian}). 
        Their images modulo two would consequently be linearly dependent.
        Hence the chosen vertices form an independent set, and \(k\leq\alpha(\Gamma)\).
    \end{proof}
\end{proposition}
\citeauthor{Hermiller.Sunic:2007} observe more strongly that the vertices of a connected subgraph 
with non-trivial images all have images in a common cyclic subgroup~\cite[Lemma~3.2]{Hermiller.Sunic:2007}.

\begin{corollary}\label{cor:corank-np-hard}
    Restricted to standard presentations of right-angled Artin groups, 
    \Corank{} is \NP-complete and \pCorank{} is \W{1}-complete.
    In particular, \Corank{} is \NP-hard.
    \begin{proof}
        The correspondence between a graph \(\Gamma\) and the standard presentation of \(A_\Gamma\) 
        is polynomial-time computable in both directions, and we keep \(k\).
        By \Cref{prop:corank-raag}, \(\alpha(\Gamma)\geq k\) if and only if \(\corank(A_\Gamma)\geq k\).
        So the restricted problems are equivalent to \IS{} and \pIS{}, 
        which are \NP-complete~\cite[GT20]{Garey.Johnson:1979} and \W{1}-complete~\cite{Downey.Fellows:1995}.
    \end{proof}
\end{corollary}

On standard presentations of right-angled Artin groups, every slice of \pCorank{} asks whether \(\alpha(\Gamma)\geq k\) 
for fixed \(k\), and is therefore in \DP{}. 
Hardness for \(k\geq 2\) and general finitely presented groups thus requires a different construction.

The idea is to encode the Boolean values
by the identity and a non-trivial element of a free group.
Let \(\Phi\) be an instance of 
\problemFont{Positive\text-1\text-in\text-3\text-SAT} with variables \(1,\dots,n\) 
and \(m\) clauses \((i,j,\ell)\).
Put \(V_i=x_iA^{-1}\), and let \(G_\Phi\) be the group generated by 
\(A,B,x_1,\dots,x_n\) subject to the relators
\begin{align*}
    &[x_i,x_j] && (1\leq i<j\leq n),\\
    &[x_i,A],\quad [x_i,BV_iB^{-1}] && (1\leq i\leq n),\\
    &x_ix_jx_\ell A^{-1} && ((i,j,\ell)\text{ a clause}).
\end{align*}
This presentation has size \(O(n^2+m)\).
The generators \(A\) and \(B\) make a non-cyclic image possible.
The commutators \([x_i,x_j]\) and \([x_i,A]\) ensure that \(A\) and the variable generators 
generate an abelian subgroup, hence a cyclic subgroup in every free image.
The conjugation relators \([x_i,BV_iB^{-1}]\) exploit malnormality of maximal cyclic subgroups 
to force \(x_i\in\{e,A\}\) in every non-cyclic free image.
The clause relators then correspond to the integer equations \(\sigma_i+\sigma_j+\sigma_\ell=1\) 
on the Boolean hypercube.

\begin{theorem}\label{thm:corank-formula}
    Let \(\Phi\) be an instance of \problemFont{Positive\text-1\text-in\text-3\text-SAT}.
    Then \(\corank(G_\Phi)=2\) if \(\Phi\) is satisfiable, and \(\corank(G_\Phi)=1\) otherwise.
    \begin{proof}
        Sending \(B\) to a generator of \(\ZZ\) and all other generators to \(0\) sends every relator to \(0\), so \(\corank(G_\Phi)\geq 1\).
        A satisfying assignment \(\sigma\) gives an epimorphism onto \(F(a,b)\) by
        \[
            A\mapsto a,\quad B\mapsto b,\quad\text{and}\quad x_i\mapsto a^{\sigma_i}.
        \]
        Indeed, \(A\) and all \(x_i\) map to powers of \(a\), either \(x_i\) or \(V_i\) has trivial image, 
        and the clause relators vanish by assumption.

        Conversely, consider a non-cyclic free image \(F\) of \(G_\Phi\), 
        and denote the images of the generators by the same letters.
        The subgroup generated by \(A,x_1,\dots,x_n\) is abelian, and non-trivial, 
        since otherwise \(F\) would be generated by \(B\).
        Hence it is contained in a maximal cyclic subgroup \(C\) of \(F\) 
        by \Cref{lem:free-centralisers}(\ref{lem:free-centralisers:abelian}), and \(B\notin C\).
        If \(x_i\neq e\), then \(C\subseteq C_F(x_i)\), which is cyclic by \Cref{lem:free-centralisers}(\ref{lem:free-centralisers:cyclic}), 
        so \(C_F(x_i)=C\) by maximality of \(C\).
        As \(V_i\in C\), the relator \([x_i,BV_iB^{-1}]\) gives
        \[
            BV_iB^{-1}\in C\cap BCB^{-1}=\{e\}
        \]
        by \Cref{lem:free-centralisers}(\ref{lem:free-centralisers:malnormal}).
        Thus \(x_i\in\{e,A\}\) for every \(i\). 
        In particular, \(F\) is generated by \(A\) and \(B\), and \(A\neq e\).
        Writing \(x_i=A^{\sigma_i}\) with \(\sigma_i\in\{0,1\}\), each clause relator becomes
        \[
            A^{\sigma_i+\sigma_j+\sigma_\ell-1}=e.
        \]
        Since \(A\) has infinite order, \(\sigma\) satisfies \(\Phi\).
        Hence every non-cyclic free image has rank two and determines a satisfying assignment.
    \end{proof}
\end{theorem}

\begin{table}[tbp]
\centering
\caption{The clauses in \Cref{ex:corank-formula}, their integer equations and the corresponding relators.}
\label{tab:clauses}
\setlength{\tabcolsep}{1em}
\renewcommand{\arraystretch}{1.2}
\begin{tabular}{ccc}
\toprule
Clause & Equation & Relator\\
\midrule
\((1,2,3)\) & \(\sigma_1+\sigma_2+\sigma_3=1\) & \(x_1x_2x_3A^{-1}\)\\
\((1,2,4)\) & \(\sigma_1+\sigma_2+\sigma_4=1\) & \(x_1x_2x_4A^{-1}\)\\
\((1,3,4)\) & \(\sigma_1+\sigma_3+\sigma_4=1\) & \(x_1x_3x_4A^{-1}\)\\
\((2,3,4)\) & \(\sigma_2+\sigma_3+\sigma_4=1\) & \(x_2x_3x_4A^{-1}\)\\
\bottomrule
\end{tabular}
\end{table}

\begin{example}\label{ex:corank-formula}
    Let \(\Phi\) have the first three clauses in \Cref{tab:clauses} and \(\Phi'\) all four.
    The assignment \(\sigma=(1,0,0,0)\) satisfies \(\Phi\), and the homomorphism \(G_\Phi\to F(a,b)\) given by
    \[
        A\mapsto a,\qquad B\mapsto b,\qquad x_1\mapsto a,\qquad x_2,x_3,x_4\mapsto e
    \]
    is well defined and onto, so \(\corank(G_\Phi)=2\).
    For \(\Phi'\), the sum of the four equations is
    \[
        3(\sigma_1+\sigma_2+\sigma_3+\sigma_4)=4,
    \]
    which has no integer solution, so \(\Phi'\) is unsatisfiable and \(\corank(G_{\Phi'})=1\) 
    by \Cref{thm:corank-formula}, although \(G_{\Phi'}\) differs from \(G_\Phi\) by a single relator.
\end{example}

To pass from \(k=2\) to arbitrary \(k\geq 2\), we adjoin free factors, under which the corank is additive.
\begin{lemma}[{\cite[Thm.~3.2]{Jaco:1972}}]\label{lem:corank-free-product}
    For finitely presented groups \(G\) and \(H\), \(\corank(G*H)=\corank(G)+\corank(H)\).
    \begin{proof}
        Free products of surjections give \(\corank(G*H)\geq\corank(G)+\corank(H)\).
        Conversely, let \(\psi\colon G*H\twoheadrightarrow F_r\).
        By \Cref{thm:nielsen-schreier}, \(\psi(G)\) and \(\psi(H)\) are free, 
        and as finitely generated quotients of \(G\) and \(H\) their ranks are at most \(\corank(G)\) and \(\corank(H)\).
        Since they generate \(F_r\), we get \(r\leq\corank(G)+\corank(H)\).
    \end{proof}
\end{lemma}

\begin{corollary}\label{thm:corank-fixed-k-np-hard}
    For every \(k\geq 2\), \(\pCorank_k\) is \NP-hard.
    \begin{proof}
        We reduce from \problemFont{Positive\text-1\text-in\text-3\text-SAT}, 
        which is \NP-complete by \Cref{thm:p1in3sat-np-complete}.
        For fixed \(k\geq 2\), map \(\Phi\) to the presentation of \(G_\Phi*F_{k-2}\) 
        obtained by adjoining \(k-2\) generators without relators, which takes polynomial time.
        By \Cref{thm:corank-formula} and \Cref{lem:corank-free-product}, 
        \(\corank(G_\Phi*F_{k-2})\) is \(k\) if \(\Phi\) 
        is satisfiable and \(k-1\) otherwise.
    \end{proof}
\end{corollary}

\begin{corollary}\label{cor:corank-para-np-hard}
    \pCorank{} is \para\NP-hard. Unless \(\DP=\NP\), it is not in \XP.%
    \begin{proof}
        Let \(L\in\para\NP\) be decided by a nondeterministic algorithm \(A\) in time \(f(k)\cdot|x|^c\).
        Then
        \[
            \{\,(x,k,1^m)\mid A\text{ accepts }(x,k)\text{ within }m\cdot|x|^c\text{ steps}\,\}
        \]
        is in \NP, so it reduces to the slice for \(k=2\) by \Cref{thm:corank-fixed-k-np-hard}.
        Padding with \(m=f(k)\) gives a parametrised reduction from \(L\) to \pCorank{}.
        Every slice of a problem in \XP{} is in \DP~\cite{Flum.Grohe:2006},
        thus \(\pCorank\in\XP\) only if \(\DP=\NP\).
    \end{proof}
\end{corollary}

\section{Quadratic presentations in polynomial time}\label{sec:quadratic}
For quadratic presentations, the corank is read off from a surface glued from the relators.
A presentation \(\langle X\mid R\rangle\) is \emph{quadratic} if every generator occurs 
at most twice in \(R\) altogether, counting \(x\) and \(x^{-1}\).
The \emph{star graph} \(\Gamma(R)\) is the
undirected multigraph with vertices \(y^{\pm1}\) for the
generators \(y\) occurring in \(R\) and an edge between \(u^{-1}\)
and \(v\) for every cyclically consecutive pair \(uv\) in a relator \(w\in R\)~\cite[p.~61]{Lyndon.Schupp:1977}.
Loops and parallel edges are allowed, and a loop contributes
two to the degree of its vertex. Each occurrence of a generator \(y\) contributes one to the degrees of \(y\) and \(y^{-1}\), 
so every vertex has degree at most two, and the components of \(\Gamma(R)\) are paths and cycles.

\begin{theorem}\label{thm:corank-quadratic}
    Let \(G=\langle X\mid R\rangle\) be quadratic with non-empty relators, 
    and let \(X_0\subseteq X\) be the set of generators that do not occur in \(R\).
    Gluing a \(|w|\)-gon for each \(w\in R\) along equally labelled sides gives a compact surface 
    with components \(\Sigma_1,\dots,\Sigma_c\) and \(V\) vertices, 
    where \(V\) is the number of components of \(\Gamma(R)\). Then
    \[
        \corank(G)=|X_0|+V-c+\sum_{i=1}^c\kappa(\Sigma_i),
    \]
    with \(\kappa(\Sigma)=1-\chi(\Sigma)\) if \(\partial\Sigma\neq\emptyset\) 
    and \(\kappa(\Sigma)=\lfloor(2-\chi(\Sigma))/2\rfloor\) if \(\Sigma\) is closed.
    In particular, the corank of a quadratic presentation is computable in polynomial time, 
    in fact in near-linear time using union-find.
    \begin{proof}
        The presentation complex of \(\langle X\mid R\rangle\) arises from the surface by identifying all \(V\) vertices 
        and attaching a circle for each element of \(X_0\). Hence
        \[
            G\cong F_{|X_0|+V-c}*\pi_1(\Sigma_1)*\dots*\pi_1(\Sigma_c),
        \]
        and by \Cref{lem:corank-free-product} it remains to show that \(\corank(\pi_1(\Sigma))=\kappa(\Sigma)\) for every component \(\Sigma\).
        If \(\partial\Sigma\neq\emptyset\), then \(\pi_1(\Sigma)\) is free of rank \(1-\chi(\Sigma)\).
        Let \(\Sigma\) be closed, and put \(b=\dim H^1(\Sigma;\mathbb{F}_2)=2-\chi(\Sigma)\).

        An epimorphism \(\pi_1(\Sigma)\to F_k\) embeds \(H^1(F_k;\mathbb{F}_2)\) in \(H^1(\Sigma;\mathbb{F}_2)\) 
        as an isotropic subspace for the cup product, as \(H^2(F_k;\mathbb{F}_2)=0\).
        The cup product form is nondegenerate by Poincar\'e duality, so \(k\leq b/2\).

        Conversely, \(\pi_1(\Sigma)\) has a presentation with the single relator \(\prod_{i=1}^{b/2}[a_i,b_i]\) or \(x_1^2\cdots x_b^2\).
        In the first case, sending every \(b_i\) to \(e\) gives an epimorphism onto \(F(a_1,\dots,a_{b/2})\).
        In the second case, sending \(x_{2i-1}\mapsto t_i\) and \(x_{2i}\mapsto t_i^{-1}\) for \(i\leq\lfloor b/2\rfloor\), 
        and a leftover generator to \(e\), gives an epimorphism onto \(F(t_1,\dots,t_{\lfloor b/2\rfloor})\).
        Hence \(\corank(\pi_1(\Sigma))=\lfloor b/2\rfloor=\kappa(\Sigma)\).

        The components of \(\Gamma(R)\), and those of the surface, which correspond to the classes of relators 
        linked by common generators, are computed by union-find in near-linear time.
        For each \(\Sigma_i\), \(\chi(\Sigma_i)\) is the number of its vertices minus the number of generators occurring 
        in its relators plus the number of its relators, 
        and \(\partial\Sigma_i\neq\emptyset\) if and only if one of these generators occurs only once.
    \end{proof}
\end{theorem}
The \NP-completeness of solving quadratic equations over
free groups with coefficients~\cite[Thms.~2.2 and~3.11]{Kharlampovich.Lysenok.Myasnikov.Touikan:2008} concerns a
different problem from computing the corank.

\begin{example}\label{ex:quadratic-reduction}
    Let 
    \[
        G=\langle a,b,c,t,z\mid tz,\ aba^{-1}c,\ c^{-1}b^{-1}\rangle.
    \]
    Every generator occurs, so \(X_0=\emptyset\).
    The relator \(tz\) gives a disc with \(V=2\), \(\chi=1\) and \(\kappa=0\).
    The other two relators give a torus with \(V=1\), \(\chi=1-3+2=0\) and \(\kappa=1\).
    Hence
    \[
        \corank(G)=0+(3-2)+0+1=2.
    \]
\end{example}

\begin{figure}[tbp]
\centering
\begin{tikzpicture}[x=1pt,y=1pt,font=\footnotesize,
  line width=.45pt, line join=round]
\foreach \id/\ang/\pos/\lab in {
  D/157.5/left/d^{-1},d/202.5/left/d,
  C/247.5/below/c^{-1},c/292.5/below/c,
  F/337.5/right/f^{-1},f/22.5/right/f,
  E/67.5/above/e^{-1},e/112.5/above/e}{
  \coordinate (\id) at (\ang:35pt);
  \fill (\id) circle (1.35pt) node[\pos,inner sep=2pt] {$\lab$};
}
\draw (D)--(d)--(C) (e)--(E) (f)--(F)--(c);
\coordinate (b) at (11,10);
\coordinate (B) at (13,-9);
\fill (b) circle (1.35pt) node[right,inner sep=2pt] {$b$};
\fill (B) circle (1.35pt) node[below right,inner sep=2pt] {$b^{-1}$};
\draw (E)--(b) (f)--(B)--(c);
\coordinate (a) at (-13,-9);
\coordinate (A) at (-11,10);
\fill (a) circle (1.35pt) node[right,inner sep=2pt] {$a$};
\fill (A) circle (1.35pt) node[above right,inner sep=2pt] {$a^{-1}$};
\draw (C)--(a)--(D) (e)--(A)--(b);
\end{tikzpicture}
\caption{The star graph \(\Gamma(W)\) in \Cref{ex:quadratic}, with the cycles \(C_1\), \(C_2\) and \(C_3\).}
\label{fig:quadratic}
\end{figure}
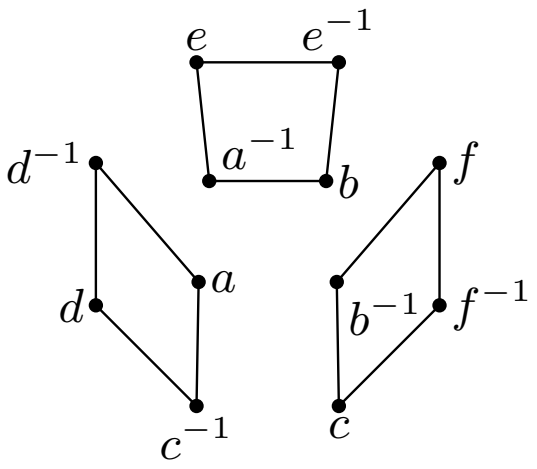

\begin{example}\label{ex:quadratic}
    Let \(G=\langle a,b,c,d,e,f\mid W\rangle\) with \(W=d^2ae^2bf^2cabc\).
    The star graph \(\Gamma(W)\) consists of the cycles \(C_1=(d^{-1},d,c^{-1},a)\), \(C_2=(a^{-1},e,e^{-1},b)\) 
    and \(C_3=(b^{-1},f,f^{-1},c)\), so \(V=3\) (\Cref{fig:quadratic}).
    Every generator occurs twice in \(W\), so the surface is closed and connected, 
    with \(\chi=3-6+1=-2\) and \(\kappa=2\). Hence
    \[
        \corank(G)=2+2=4.
    \]
\end{example}

\begin{remark}
    The distinction between a single quadratic word and a
    system of quadratic words is important here.
    Proposition~I.7.14 of~\cite{Lyndon.Schupp:1977} is false as printed.
    Indeed, consider
    \[
        S=\{\,x_1x_2,\ x_1x_2^{-1}\,\}.
    \]
    This is a strictly quadratic set of total length four.
    Its star graph is a single cycle, so \(S\) is minimal by~\cite[Prop.~I.7.8]{Lyndon.Schupp:1977}. 
    However,
    \[
        \langle x_1,x_2\mid S\rangle\cong\ZZ/2
    \]
    has corank zero, whereas \(\lfloor 4/4\rfloor=1\).
    By \Cref{thm:corank-quadratic}, for a strictly quadratic set \(S\) of \(s\) non-empty words 
    of total length \(|S|\) with connected star graph, the inner rank is \(\lfloor(|S|+2-2s)/4\rfloor\).
\end{remark}

Allowing three occurrences already gives the general problem.
\begin{proposition}\label{prop:corank-three}
    Every finite presentation converts in polynomial time into a presentation of an isomorphic group of at most four times its size 
    in which every generator occurs at most three times.
    In particular, \Corank{} and \(\pCorank_k\) for \(k\geq 2\) remain \NP-hard on such presentations.
    \begin{proof}
        This is the construction of \citeauthor{Aitchison.Reeves:2012}~\cite[Thm.~5]{Aitchison.Reeves:2012}, 
        who identify the copies cyclically to obtain exactly three occurrences; we use a path.
        If \(x\) occurs \(d\geq 1\) times, replace its \(j\)-th occurrence by a new generator \(x_j\) 
        and add the relators \(x_j^{-1}x_{j+1}\) for \(1\leq j<d\).
        Generators that do not occur are kept unchanged.
        This is a sequence of Tietze moves, and each \(x_j\) occurs at most three times.
        A generator occurring \(d\geq 1\) times adds \(d-1\) generators and \(d-1\) relators of total length \(2(d-1)\), 
        so for a presentation of size \(N\) the size grows by at most \(3N\) and is at most \(4N\).
        Composing with the reductions of \Cref{cor:corank-np-hard,thm:corank-fixed-k-np-hard} gives the claim.
    \end{proof}
\end{proposition}

\section{Upper bounds}
For \(k=1\), every epimorphism onto \(\ZZ\) factors through the abelianisation of \(G\).
Its free rank can be read from the exponent sums of the defining relators.
\begin{proposition}\label{prop:corank-one}
    \(\pCorank_1\in\DP\).
    \begin{proof}
        \(G\) surjects onto \(F_1\cong\ZZ\) if and only if its abelianisation is infinite.
        For this, the integer matrix of exponent sums of the relators has to have rank 
        over \(\QQ\) less than the number of generators. 
        This rank is computed by Gaussian elimination, hence in polynomial time.
    \end{proof}
\end{proposition}

The general case rests on the same idea, with abelianisations taken modulo two.
A homomorphism \(\langle X\mid R\rangle\to F_k\) is the same as a solution over \(F_k\) of the system of equations 
\(r=e\), \(r\in R\), with the generators \(X\) as variables.
Restrictions on such solutions are expressed by rational constraints.
An instance of the existential theory of equations with rational constraints over \(F_k\) is a sentence 
\(\exists x_1,\dots,x_n\,\varphi\), where \(\varphi\) is a Boolean combination of equations \(u=v\), 
with \(u,v\) words over the variables and a basis of \(F_k\) and its inverses, 
and constraints \(x_i\in C\), with \(C\subseteq F_k\) a rational subset given by a nondeterministic finite automaton.
Its size includes the quantifier block, the Boolean formula with its word equations,
and the automata specifying the rational constraints.
Deciding the truth of such a sentence is in \PSPACE~\cite[Thm.~3]{Diekert.Gutierrez.Hagenah:2005}.

Reduction modulo two discards information and does not determine
whether a given homomorphism \(\varphi\colon G\to F_k\) is
surjective. Surjectivity after reduction modulo two nevertheless
suffices to guarantee that the image of \(\varphi\), which is free
by \Cref{thm:nielsen-schreier}, admits a free quotient of rank \(k\).
\begin{lemma}\label{lem:mod-two-rank}
    Let \(\pi\colon F_k\to F_k^{\mathrm{ab}}\otimes\mathbb{F}_2\cong\mathbb{F}_2^k\) be abelianisation 
    followed by reduction modulo two. Then \(\corank(G)\geq k\) if and only if there exists a homomorphism 
    \(\varphi\colon G\to F_k\) such that \(\pi\circ\varphi\) is surjective.
    \begin{proof}
        The forward implication is immediate. Conversely, let \(H=\varphi(G)\).
        By \Cref{thm:nielsen-schreier}, \(H\) is free, of finite rank \(r\) since \(G\) is finitely generated.
        The surjection
        \[
            H^{\mathrm{ab}}\otimes\mathbb{F}_2\cong\mathbb{F}_2^r\to\mathbb{F}_2^k
        \]
        implies \(r\geq k\). Hence \(G\) surjects onto \(H\), which surjects onto \(F_k\).
    \end{proof}
\end{lemma}

For instance, \(x\mapsto a_1^3\), \(y\mapsto a_2\) defines a homomorphism \(F(x,y)\to F(a_1,a_2)\) 
that is not surjective, although its composition with \(\pi\) is; \Cref{ex:pspace} illustrates this in more detail.

By \Cref{lem:mod-two-rank}, it suffices to require that the images of the generators span \(\mathbb{F}_2^k\).
Equivalently, \(k\) of them form a basis, and after an automorphism of \(F_k\) this is the standard basis.
So it suffices to prescribe the exponent sums modulo two of \(k\) chosen generator images.
\begin{theorem}\label{prop:corank-pspace}
    \(\Corank\in\PSPACE\). In particular, \(\pCorank_k\in\PSPACE\) for every \(k\in\NN\).

    \begin{proof}
        To decide \Corank{} it suffices by \Cref{lem:mod-two-rank} to establish the existence of a 
        homomorphism \(\varphi\colon G\to F_k\) such that \(G\to F_k\to\mathbb{F}_2^k\) is surjective.

        Let \(G=\langle X\mid R\rangle\) with \(X=\{\,x_1,\dots,x_n\,\}\).
        If \(k=0\), we accept. If \(k>n\), we reject since
        \(\corank(G)\leq n\). Hence suppose \(1\leq k\leq n\), and
        let \(a_1,\dots,a_k\) be a basis of \(F_k\), and for \(j\leq k\) and 
        \(b\in\mathbb{F}_2\) let \(P_{j,b}\subseteq F_k\) be the set of elements whose 
        exponent sum in \(a_j\) is \(b\) modulo \(2\).

        A two-state automaton for \(P_{j,b}\) starts at \(0\) and accepts at \(b\).
        Reading \(a_j\) or \(a_j^{-1}\) switches states, and every other letter leaves the state unchanged.
        Free cancellation preserves parity, so the accepted words represent precisely \(P_{j,b}\).
        There are \(2k\) letters and two transitions per letter.
        Let \(y_1,\dots,y_n\) be the generator-image variables, and introduce variables \(w_1,\dots,w_k\).
        Consider the existential closure over \(F_k\) of the formula
        \begin{equation}
            \begin{aligned}
                &\bigwedge_{r\in R}r(y_1,\ldots,y_n)=e\\
                {}\land{}&\bigwedge_{j=1}^{k}\bigvee_{i=1}^{n}w_j=y_i\\
                {}\land{}&\bigwedge_{j,\ell=1}^{k}w_j\in P_{\ell,\delta_{j\ell}},
            \end{aligned}
            \label{eq:logic}
        \end{equation}
        where \(r(y_1,\dots,y_n)\) is the word obtained from \(r\) by replacing each \(x_i\) by \(y_i\).
        Each \(w_j\) is one of the generator images,
        and the parity constraints say that \(\pi(w_j)\) is the \(j\)-th standard basis vector \(e_j\).

        A solution gives a homomorphism \(\varphi\colon G\to F_k\) via \(y_i=\varphi(x_i)\).
        Since each standard basis vector \(e_j\) is the image under \(\pi\) of \(w_j\in\varphi(G)\), 
        \(\pi\circ\varphi\) is surjective, and \Cref{lem:mod-two-rank} applies.
        Conversely, if \(\corank(G)\geq k\), choose a homomorphism \(\varphi\) with \(\pi\circ\varphi\) surjective,
        and choose \(i_1,\dots,i_k\) such that \(\pi\varphi(x_{i_1}),\dots,\pi\varphi(x_{i_k})\) form a basis of \(\mathbb{F}_2^k\).
        The group \(\mathrm{GL}_k(\mathbb{F}_2)\) is generated by the matrices \(I+E_{ij}\), \(i\neq j\),
        each induced by a Nielsen automorphism of \(F_k\),
        so some \(\alpha\in\operatorname{Aut}(F_k)\) gives \(\pi\alpha\varphi(x_{i_j})=e_j\) for all \(j\).
        Put \(y_i=\alpha\varphi(x_i)\) and \(w_j=y_{i_j}\).
        Then all parity constraints hold.
        Hence \(\corank(G)\geq k\) if and only if the existential closure of \eqref{eq:logic} holds over \(F_k\).

        The formula contains \(n+k\) variables.
        The disjunctions have total size \(O(nk)\),
        and the \(k^2\) parity constraints have total automaton size \(O(k^3)\).
        Thus its size is
        \[
            O\Bigl(nk+\sum_{r\in R}|r|+k^3\Bigr)
        \]
        and its binary encoding has polynomial size.
        The rational constraints are separate atomic formulae, each given by its own automaton with two states, 
        so no product automaton, whose size may be exponential in \(k\), is constructed.
        Its truth is decidable in \PSPACE{}, uniformly in \(k\), by~\cite[Thm.~3]{Diekert.Gutierrez.Hagenah:2005}, 
        whose input includes the alphabet of the free group.
    \end{proof}
\end{theorem}

\begin{figure}[tbp]
\centering
\begin{tikzpicture}[x=5mm,y=5mm,font=\footnotesize,>=Stealth,
  gen1/.style={blue!70!black},gen2/.style={red!60!black},
  mO/.style={circle,fill=black,inner sep=1.4pt},
  mA/.style={circle,fill=blue!70!black,inner sep=1.4pt},
  mB/.style={rectangle,fill=red!60!black,inner sep=1.6pt},
  mC/.style={diamond,draw=black,fill=white,line width=.5pt,inner sep=1.2pt}]
  \fill[gray!18] (0,0)--(3,1)--(3,4)--(0,3)--cycle;
  \foreach \i in {-1,...,4}\foreach \j in {0,...,4}
    \fill[gray!55] (\i,\j) circle (1pt);
  \draw[line width=.45pt] (3,1)--(3,4)--(0,3);
  \draw[->,gen1,line width=.8pt] (0,0)--(3,1);
  \draw[->,gen2,line width=.8pt] (0,0)--(0,3);
  \node[mO] at (0,0) {}; \node[mA] at (3,1) {};
  \node[mB] at (0,3) {}; \node[mC] at (3,4) {};
  \node[below left] at (0,0) {\((0,0)\)};
  \node[below right] at (3,1) {\((3,1)\)};
  \node[anchor=east] at (-0.15,3.5) {\((0,3)\)};
  \node[above right] at (3,4) {\((3,4)\)};
  \draw[->] (5.6,2) -- node[above]{\(\bmod\,2\)} (8.4,2);
  \begin{scope}[xshift=55mm,x=20mm,y=20mm]
    \draw[dotted] (0,0)--(1,0)--(1,1)--(0,1)--cycle;
    \draw[->,gen1,line width=.8pt] (0,0)--(1,1);
    \draw[->,gen2,line width=.8pt] (0,0)--(0,1);
    \node[mO] at (0,0) {}; \node[mA] at (1,1) {};
    \node[mB] at (0,1) {}; \node[mC] at (1,0) {};
    \node[below left] at (0,0) {\((0,0)\)};
    \node[above right] at (1,1) {\((1,1)\)};
    \node[above left] at (0,1) {\((0,1)\)};
    \node[below right] at (1,0) {\((1,0)\)};
  \end{scope}
\end{tikzpicture}
\caption{The lattice \(\Lambda\) and a fundamental parallelogram in
\Cref{ex:pspace}. The integer points in the interior of the parallelogram witness
the failure of surjectivity on abelianisations, while the four
vertices represent all residue classes modulo two.}
\label{fig:lattice}
\end{figure}
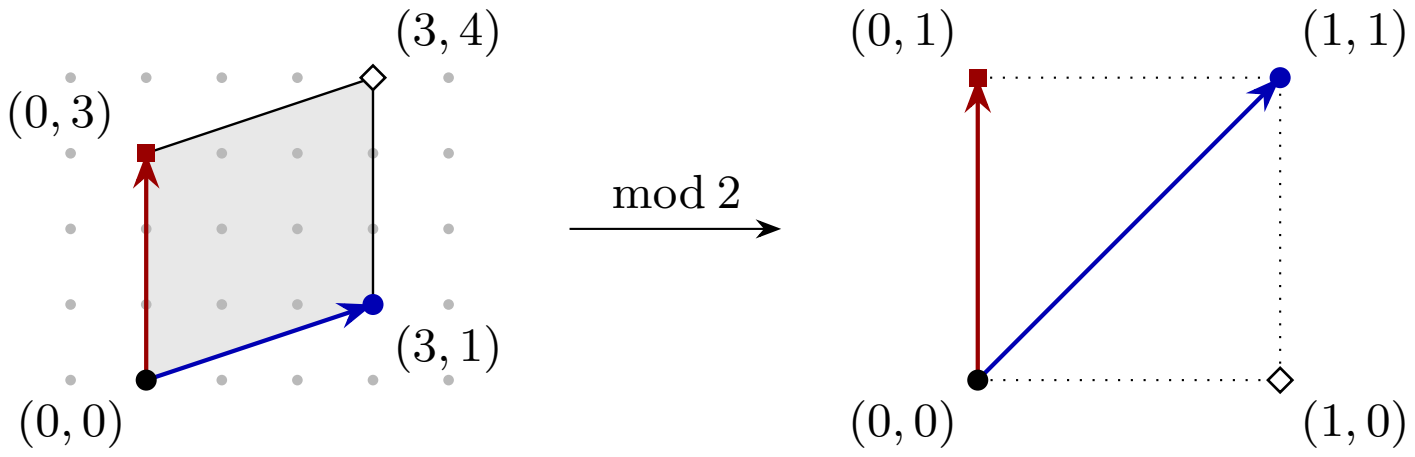

\begin{example}\label{ex:pspace}
    Let \(G=\langle x,y,z\mid [x,z]\rangle\), the right-angled Artin group of the graph with the edge \(\{x,z\}\) 
    and the isolated vertex \(y\), so that \(\corank(G)=2\) by \Cref{prop:corank-raag}, and let \(k=2\).
    The homomorphism \(\varphi\colon G\to F(a_1,a_2)\) given by
    \[
        x\mapsto a_1^3a_2,\qquad y\mapsto a_2^3,\qquad z\mapsto(a_1^3a_2)^2
    \]
    is well defined, since the images of \(x\) and \(z\) commute. The image of the induced homomorphism on
    abelianisations is the lattice
    \[
        \Lambda=\ZZ(3,1)+\ZZ(0,3)
        \subseteq\ZZ^2,
    \]
    since the image of \(z\) is twice that of \(x\).
    A fundamental parallelogram of \(\Lambda\) has area
    \[
        \left\lvert\det
        \begin{pmatrix}
            3 & 0\\
            1 & 3
        \end{pmatrix}\right\rvert=9,
    \]
    so \(\Lambda\) has index nine and \(\varphi\) is not surjective.
    Nevertheless, the four vertices \((0,0)\), \((3,1)\), \((0,3)\)
    and \((3,4)\) of this parallelogram represent all four residue
    classes modulo two, as illustrated in \Cref{fig:lattice}.

    Indeed, the generator images modulo two are
    \[
        \pi(\varphi(x))=(1,1),\qquad \pi(\varphi(y))=(0,1),\qquad \pi(\varphi(z))=(0,0).
    \]
    With \(\alpha\colon a_1\mapsto a_1a_2^{-1},\ a_2\mapsto a_2\), the homomorphism \(\alpha\circ\varphi\) gives
    \[
        w_1=y_1=(a_1a_2^{-1})^3a_2,\qquad w_2=y_2=a_2^3,
    \]
    with exponent sums \((3,-2)\) and \((0,3)\), so \eqref{eq:logic} holds.
    So \(\varphi\) is not surjective, since its abelianised image has index nine, 
    while its image nevertheless admits an epimorphism onto \(F_2\) by the proof of \Cref{lem:mod-two-rank}.
\end{example}

Binary search on \(0\leq k\leq |X|\), reusing the space of
\Cref{prop:corank-pspace} at each step, yields the following.
\begin{corollary}\label{cor:corank-fpspace}
    Computing the corank of a finitely presented group is in \FPSPACE.
\end{corollary}

\section*{Software availability}
An implementation in \texttt{OSCAR}~\cite{OSCAR:2026,OSCAR:2025} is available at \url{https://zenodo.org/records/25933847}.
For quadratic presentations it implements \Cref{thm:corank-quadratic}.
For general presentations it uses an alternative formulation of \Cref{lem:mod-two-rank}.
It enumerates assignments of vectors spanning \(\mathbb{F}_2^k\) to the generators up to the action of
\(\mathrm{GL}_k(\mathbb{F}_2)\), testing whether any such assignment is realised by a homomorphism
\(\varphi\colon G\to F_k\) after reduction modulo two.
The resulting systems of equations with rational constraints are solved using the recompression algorithm of
\citeauthor{Diekert.Jez.Plandowski:2016}~\cite{Diekert.Jez.Plandowski:2016}.

\section*{Acknowledgement}
The author is supported by the EPSRC AI Hub on Mathematical Foundations of Intelligence: An ``Erlangen Programme'' for AI No. EP/Y028872/1.

\subsection*{AI usage}
AI was used to propose relevant literature, generate candidate statements and proofs,
and search for possible counterexamples. The models used are Claude Opus 5.5 Medium 
and Sonnet 5.5 Medium. All AI outputs were generated under careful human guidance, 
reviewed and verified by the author, who takes full responsibility for the final content.

\printbibliography

@article{Downey.Fellows:1995,
	author = {Downey, Rod G. and Fellows, Michael R.},
	title = {Fixed-parameter tractability and completeness {II}: On completeness for {W[1]}},
	journaltitle = {Theoretical Computer Science},
	volume = {141},
	number = {1--2},
	date = {1995},
	pages = {109--131},
	doi = {10.1016/0304-3975(94)00097-3},
}

@article{Baik.Petri.Raimbault:2020,
	author = {Baik, Hyungryul and Petri, Bram and Raimbault, Jean},
	title = {Subgroup growth of right-angled {A}rtin and {C}oxeter groups},
	journaltitle = {Journal of the London Mathematical Society},
	volume = {101},
	number = {2},
	pages = {556--588},
	date = {2020},
	doi = {10.1112/jlms.12277},
}

@article{Razborov:1985,
	author = {Razborov, A. A.},
	title = {On systems of equations in a free group},
	journaltitle = {Mathematics of the USSR-Izvestiya},
	volume = {25},
	number = {1},
	pages = {115--162},
	date = {1985},
	doi = {10.1070/IM1985v025n01ABEH001272},
	note = {Translated from Izv. Akad. Nauk SSSR Ser. Mat. 48 (1984), no. 4, 779--832},
}

@misc{Elder.Shen.Weiss:2026,
	author = {Elder, Murray and Shen, Jerry and Weiß, Armin},
	title = {Epimorphism testing with dihedral targets},
	date = {2026},
	eprint = {2610.39487},
	eprinttype = {arXiv},
	eprintclass = {math.GR},
}

@article{Diekert.Gutierrez.Hagenah:2005,
	author = {Diekert, Volker and Gutierrez, Claudio and Hagenah, Christian},
	title = {The existential theory of equations with rational constraints in free groups is {PSPACE}-complete},
	journaltitle = {Information and Computation},
	volume = {202},
	number = {2},
	date = {2005},
	pages = {105--140},
	doi = {10.1016/j.ic.2005.04.002},
}

@book{Flum.Grohe:2006,
	title = {Parameterized Complexity Theory},
	author = {Flum, Jörg and Grohe, Martin},
	series = {Texts in Theoretical Computer Science. An EATCS Series},
	publisher = {Springer},
	location = {Berlin, Heidelberg},
	date = {2006},
	doi = {10.1007/3-540-29953-X},
}

@book{Lyndon.Schupp:1977,
	title = {Combinatorial Group Theory},
	author = {Lyndon, Roger C. and Schupp, Paul E.},
	series = {Ergebnisse der Mathematik und ihrer Grenzgebiete},
	volume = {89},
	publisher = {Springer},
	location = {Berlin, Heidelberg, New York},
	date = {1977},
}

@book{Garey.Johnson:1979,
	author = {Garey, Michael R. and Johnson, David S.},
	title = {Computers and Intractability: A Guide to the Theory of {NP}-Completeness},
	publisher = {W. H. Freeman},
	location = {San Francisco},
	date = {1979},
}

@article{Adian:1955,
	author = {Adyan, S. I.},
	title = {Algorithmic undecidability of problems of recognition of certain properties of groups},
	journaltitle = {Doklady Akademii Nauk SSSR},
	volume = {103},
	pages = {533--535},
	date = {1955},
	langid = {russian},
}

@article{Rabin:1958,
	author = {Rabin, Michael O.},
	title = {Recursive unsolvability of group theoretic problems},
	journaltitle = {Annals of Mathematics},
	volume = {67},
	number = {1},
	pages = {172--194},
	date = {1958},
	doi = {10.2307/1969933},
}

@article{Jaco:1972,
	title = {Geometric Realizations for Free Quotients},
	author = {Jaco, William},
	journaltitle = {Journal of the Australian Mathematical Society},
	volume = {14},
	pages = {411--418},
	date = {1972},
	doi = {10.1017/S1446788700011034},
}

@article{Hermiller.Sunic:2007,
	author = {Hermiller, Susan and Šunić, Zoran},
	title = {Poly-free constructions for right-angled {A}rtin groups},
	journaltitle = {Journal of Group Theory},
	volume = {10},
	number = {1},
	pages = {117--138},
	date = {2007},
	doi = {10.1515/jgt.2007.010},
}

@article{Kharlampovich.Lysenok.Myasnikov.Touikan:2008,
	author = {Kharlampovich, O. and Lysënok, I. G. and Myasnikov, A. G. and Touikan, N. W. M.},
	title = {The Solvability Problem for Quadratic Equations over Free Groups is {NP}-Complete},
	journaltitle = {Theory of Computing Systems},
	volume = {47},
	number = {1},
	pages = {250--258},
	date = {2010},
	doi = {10.1007/s00224-008-9153-7},
}

@article{Aitchison.Reeves:2012,
	author = {Aitchison, Iain and Reeves, Lawrence},
	title = {On the genus of infinite groups},
	journaltitle = {Mathematical Research Letters},
	volume = {19},
	number = {3},
	pages = {601--612},
	date = {2012},
	doi = {10.4310/mrl.2012.v19.n3.a8},
}

@article{Diekert.Jez.Plandowski:2016,
	author = {Diekert, Volker and Jeż, Artur and Plandowski, Wojciech},
	title = {Finding all solutions of equations in free groups and monoids with involution},
	journaltitle = {Information and Computation},
	volume = {251},
	date = {2016},
	pages = {263--286},
	doi = {10.1016/j.ic.2016.09.009},
}

@misc{OSCAR:2026,
	organization = {The OSCAR Team},
	title = {{OSCAR} -- Open Source Computer Algebra Research system, Version 1.9.0},
	date = {2026},
	url = {https://www.oscar-system.org},
	doi = {10.5281/zenodo.12077975},
}

@book{OSCAR:2025,
	editor = {Decker, Wolfram and Eder, Christian and Fieker, Claus and Horn, Max and Joswig, Michael},
	title = {The Computer Algebra System {OSCAR}: Algorithms and Examples},
	series = {Algorithms and Computation in Mathematics},
	number = {32},
	publisher = {Springer},
	location = {Cham},
	date = {2025},
	doi = {10.1007/978-3-031-62127-7},
}

\end{document}